\documentclass[11pt,reqno]{amsart}
\usepackage[T1]{fontenc}
\usepackage{lmodern}
\usepackage{amsmath,amssymb,amsthm,mathtools}
\usepackage{enumitem}
\usepackage{booktabs,array}
\usepackage[hidelinks]{hyperref}
\usepackage[margin=1.00in]{geometry}
\usepackage{needspace}
\allowdisplaybreaks[2]
\numberwithin{equation}{section}

\newtheorem{theorem}{Theorem}[section]
\newtheorem{proposition}[theorem]{Proposition}
\newtheorem{corollary}[theorem]{Corollary}
\newtheorem{lemma}[theorem]{Lemma}
\theoremstyle{definition}
\newtheorem{definition}[theorem]{Definition}
\newtheorem{example}[theorem]{Example}

\theoremstyle{remark}
\newtheorem{remark}[theorem]{Remark}

\newcommand{\C}{\mathbb C}
\newcommand{\N}{\mathbb N}
\newcommand{\T}{\mathbb T}
\newcommand{\B}{\mathcal B}

\newcommand{\Sc}{\mathcal S}
\newcommand{\Xb}{\mathcal X}
\newcommand{\norm}[1]{\left\lVert #1\right\rVert}
\newcommand{\rhoT}{\rho_{\T}}

\title[Boundary conditions and stability for FM systems]{Boundary Conditions, Structural Stability, and\\ Attractivity of Fornasini--Marchesini Systems}
\author{Alain Bourget}
\address{Department of Mathematics, California State University, Fullerton, Fullerton, California 92834, USA}
\email{abourget@fullerton.edu}
\author{Tyler McMillen}
\address{Department of Mathematics, California State University, Fullerton, Fullerton, California 92834, USA}
\email{tmcmillen@fullerton.edu}
\date{December 5, 2026}

\begin{document}
\begin{abstract}
We study how the boundary-data space and the mode of convergence affect
stability for Fornasini--Marchesini systems with possibly noncommuting
operator coefficients.  For arbitrary bounded boundary data, Pringsheim
asymptotic stability is equivalent to structural stability in finite
dimensions; for $c_0$ boundary data with radial convergence this
implication is strict, as observed by Bachelier and collaborators.
We show that Lyapunov stability is independent of the choice between
bounded and vanishing boundary data and give exact noncommutative
word-sum criteria for $c_0$ attractivity.  Our main finite-dimensional
theorem characterizes $c_0$-radial asymptotic stability by Lyapunov
stability, strict axial spectral radii, and finite critical sets of the
associated transfer matrices.  Necessity uses uniform absolute
coefficient bounds and Parseval's identity.  This provides an exact
classification of which bounded-boundary neutrally stable systems
become $c_0$-radially asymptotically stable; a quartic-contact example
shows that Lyapunov stability cannot be dropped.  We also prove
almost-everywhere strong-stability criteria for Banach-space operators
and give examples with infinite or full-circle critical sets.
\end{abstract}
\maketitle

\section{Introduction}\label{sec:introduction}
Let $X$ be a complex Banach space, and let $A,B\in\B(X)$.  We consider
Fornasini--Marchesini (FM) systems
\begin{equation}\label{eq:FM}
 x_{i,j}=Ax_{i-1,j}+Bx_{i,j-1},\qquad i,j\ge1,
\end{equation}
with boundary values on the positive coordinate semiaxes.  Two
independent choices affect the meaning of asymptotic stability:
whether the boundary sequences are arbitrary bounded sequences or
sequences vanishing at infinity, and whether convergence is tested as
$\min(i,j)\to\infty$ (Pringsheim) or as $i+j\to\infty$ (radial).
The distinction matters most on the critical spectral boundary.

Bachelier et al.\ \cite{BachelierIJC,BachelierConnections} established
that structural stability implies asymptotic stability for vanishing
boundary data with radial convergence, but not conversely.  Their
scalar example $A=B=1/2$ is asymptotically stable in that sense.
Under arbitrary bounded boundary data with Pringsheim convergence,
structural and asymptotic stability are instead equivalent in finite
dimensions \cite{BourgetMcMillenSIMAX,BourgetMcMillenMultidim,
BourgetMcMillenAttractivity}.  These statements concern different
boundary-data spaces and different convergence regions, and do not
contradict one another.

Our principal new finite-dimensional result is an exact spectral
characterization of $c_0$-radial asymptotic stability without any
commutativity assumption.  For $A,B\in M_n(\C)$, assuming the FM system
is Lyapunov stable, put
\[
 T(w)=(I-wB)^{-1}A,\qquad U(z)=(I-zA)^{-1}B
\]
whenever $\rho(A),\rho(B)<1$, and define
\[
 E_T=\{w\in\T:\rho(T(w))=1\},\qquad
 E_U=\{z\in\T:\rho(U(z))=1\}.
\]
We prove that $c_0$-radial asymptotic stability is equivalent to
\begin{equation}\label{eq:intro-main}
 \rho(A)<1,\quad \rho(B)<1,\quad E_T\text{ and }E_U\text{ are finite},
\end{equation}
\emph{in addition to Lyapunov stability}.  The necessity proof exploits
uniform Wiener-norm bounds obtained from finitely supported boundary
inputs and a Parseval argument.  Finiteness of the critical sets by
itself does not ensure Lyapunov stability: the quartic-contact
counterexample from our $2\times2$ classification
\cite{BourgetMcMillenTwoByTwo} shows the importance of this hypothesis.

As an application, the theorem identifies exactly which systems that
are neutral for bounded boundary data and Pringsheim convergence become
asymptotically stable for $c_0$ boundary data and radial convergence.
It separates dispersive critical behavior from persistent axial and
interior modes.  Our operator-valued results remain useful beyond finite
dimensions: almost-everywhere strong stability of transfer powers
suffices for $c_0$-radial attractivity on a Banach space.  Examples
show that in infinite dimensions a critical set can be infinite and
null, or even the whole circle, without destroying $c_0$-radial
attractivity.

Table~\ref{tab:four-conventions} summarizes the four stability
conventions.  In the bottom-right entry, the equivalent finite-matrix
spectral condition is given by Theorem~\ref{thm:finite-characterization}.
\begin{table}[htbp]
\centering
\caption{Asymptotic stability for the four boundary-data and convergence
conventions.  The exact $c_0$ word-sum criteria hold for bounded
operators on Banach spaces, with strong convergence; in finite
dimensions, strong convergence can be replaced by norm convergence.}
\label{tab:four-conventions}
\small
\renewcommand{\arraystretch}{1.33}
\begin{tabular}{@{}>{\raggedright\arraybackslash}p{0.84in}>{\raggedright\arraybackslash}p{2.42in}>{\raggedright\arraybackslash}p{2.42in}@{}}
\toprule
Boundary data & Pringsheim ($i,j\to\infty$) & Radial ($i+j\to\infty$) \\
\midrule
$\ell^\infty$
 & $\rho_{\T}(A,B)<1$ (finite matrices).
 & Only $A=B=0$. \\
\addlinespace[0.5em]
$c_0$
 & Lyapunov stability and $W_{p,q}A,\,W_{p,q}B\to0$ strongly as $\min(p,q)\to\infty$.
 & Lyapunov stability and $W_{p,q}A,\,W_{p,q}B\to0$ strongly as $p+q\to\infty$; equivalently \eqref{eq:intro-main} plus Lyapunov stability for finite matrices. \\
\bottomrule
\end{tabular}
\end{table}

Section~\ref{sec:definitions} fixes terminology and shows that
Lyapunov stability is independent of the boundary-data space.
Section~\ref{sec:words} develops exact word-sum criteria.
Section~\ref{sec:transfer} proves the spectral characterization and
its Banach-space antecedents.  Section~\ref{sec:structural} discusses
structural and neutral stability, including the Bachelier comparison,
while Section~\ref{sec:examples} explains the distinct
infinite-dimensional phenomena.  We conclude in
Section~\ref{sec:discussion}.

\section{Boundary spaces and convergence modes}\label{sec:definitions}
We take $\N=\{1,2,\ldots\}$.  A boundary datum is a pair
\[
 \xi=\big((x_{0,j})_{j\ge1},(x_{i,0})_{i\ge1}\big).
\]
The spaces $\ell^\infty(X)$ and $c_0(X)$ have their standard meanings,
and we use the boundary-data spaces
\[
 \Xb_\infty=\ell^\infty(X)\oplus_\infty\ell^\infty(X),
 \qquad
 \Xb_0=c_0(X)\oplus_\infty c_0(X),
\]
with norm
\[
 \norm{\xi}_\infty
 =\max\left\{\sup_{j\ge1}\norm{x_{0,j}},
               \sup_{i\ge1}\norm{x_{i,0}}\right\}.
\]
For every $\xi$, the recurrence uniquely determines the interior array
$x(\xi)=(x_{i,j})_{i,j\ge1}$ by induction on $i+j$.

\begin{definition}\label{def:stability}
Fix $\Xb\in\{\Xb_\infty,\Xb_0\}$.  The system is \emph{Lyapunov stable
on $\Xb$} if the zero solution is Lyapunov stable with respect to the
boundary norm and the supremum of all interior states.  Equivalently, since
the solution map is linear, there exists $C>0$ with
\begin{equation}\label{eq:uniform-bound}
 \sup_{i,j\ge1}\norm{x_{i,j}(\xi)}\le C\norm{\xi}_\infty
 \qquad(\xi\in\Xb).
\end{equation}
The system is \emph{Pringsheim attractive on $\Xb$} if every $\xi\in\Xb$
satisfies
\begin{equation}\label{eq:pringsheim}
 \lim_{N\to\infty}\ \sup_{i,j\ge N}\norm{x_{i,j}(\xi)}=0.
\end{equation}
It is \emph{radially attractive on $\Xb$} if every $\xi\in\Xb$ satisfies
\begin{equation}\label{eq:radial}
 \lim_{N\to\infty}\ \sup_{\substack{i,j\ge1\\i+j\ge N}}
 \norm{x_{i,j}(\xi)}=0.
\end{equation}
For either convergence mode, \emph{asymptotic stability on $\Xb$}
means Lyapunov stability and attractivity in that mode; \emph{neutral
stability for a specified convergence mode} means Lyapunov stability
without attractivity in that mode.
\end{definition}

Radial convergence implies Pringsheim convergence.  The converse is not
true: Pringsheim convergence imposes no decay requirement along a fixed row
or column.

For $c_0$ boundary sequences, the definition of radial attractivity
above is equivalent to the requirement that the \emph{entire} array,
including the coordinate semiaxes, belong to $c_0$ on the quadrant.
This is the attractivity convention used in
\cite{BachelierIJC}; its Lyapunov stability condition is measured
against arbitrary bounded boundary data, which is equivalent to
our $c_0$ Lyapunov stability by Proposition~\ref{prop:lyap-equivalence}
below.

\begin{proposition}[Independence of the boundary space]\label{prop:lyap-equivalence}
For arbitrary $A,B\in\B(X)$, the FM system is Lyapunov stable on
$\Xb_0$ if and only if it is Lyapunov stable on $\Xb_\infty$.
Moreover, the optimal constant in \eqref{eq:uniform-bound} is the same for
both spaces.
\end{proposition}
\begin{proof}
One implication is immediate because $\Xb_0\subset\Xb_\infty$.
Conversely, suppose that \eqref{eq:uniform-bound} holds for $\Xb_0$.
Fix arbitrary $\xi\in\Xb_\infty$ and an interior point $(i,j)$.  The
value $x_{i,j}(\xi)$ depends on only finitely many boundary values.
Truncate $\xi$ beyond these values to obtain finitely supported boundary
data $\eta\in\Xb_0$ satisfying
\[
 x_{i,j}(\eta)=x_{i,j}(\xi),\qquad
 \norm{\eta}_\infty\le\norm{\xi}_\infty.
\]
The bound for $\eta$ therefore holds at $(i,j)$ for $\xi$.
Taking the supremum over all interior points gives the same constant.
\end{proof}

Consequently, we shall simply write \emph{Lyapunov stable}, without
specifying $\ell^\infty$ or $c_0$.

\begin{proposition}[Radial attractivity already implies Lyapunov stability]
\label{prop:radial-implies-lyap}
Let $A,B\in\B(X)$.  If the FM system is radially attractive for
every boundary datum in $\Xb_0$, then it is Lyapunov stable, and hence
Lyapunov stable also on $\Xb_\infty$.
\end{proposition}
\begin{proof}
For each $i,j\ge1$, let $L_{i,j}:\Xb_0\to X$ take boundary data to
$x_{i,j}$.  The operator $L_{i,j}$ is bounded because each interior
state depends on only finitely many boundary values.  Radial
attractivity gives, for each fixed $\xi\in\Xb_0$, convergence to zero
as $i+j\to\infty$.  Hence
$\sup_{i,j\ge1}\|L_{i,j}\xi\|<\infty$: only finitely many pairs have
$i+j<N$.  The uniform boundedness principle on the Banach space
$\Xb_0$ yields $\sup_{i,j\ge1}\|L_{i,j}\|<\infty$, which is Lyapunov
stability on $\Xb_0$.  Proposition~\ref{prop:lyap-equivalence}
then gives the assertion for $\Xb_\infty$.
\end{proof}

\begin{proposition}[Radial attractivity with bounded boundary data]\label{prop:bounded-radial}
For arbitrary $A,B\in\B(X)$, the FM system is radially attractive on
$\Xb_\infty$ if and only if $A=B=0$.
\end{proposition}
\begin{proof}
Suppose $A\ne0$, and choose $v\in X$ with $Av\ne0$.  Set the boundary
data on $j=0$ to zero.  In the first interior row (i.e., $i=1$),
\[
 x_{1,j}=Ax_{0,j}+Bx_{1,j-1},\qquad x_{1,0}=0.
\]
For each $j$, select $x_{0,j}$ to be either $0$ or $v$ so that
\[
 \norm{x_{1,j}}\ge\tfrac12\norm{Av}.
\]
This is possible because for any $y\in X$ at least one of $\norm y$
and $\norm{y+Av}$ is at least $\norm{Av}/2$.
The resulting boundary sequence is bounded, but the states $x_{1,j}$
do not decay as $j\to\infty$.  Thus radial attractivity forces $A=0$.
Interchanging the two coordinate directions forces $B=0$.
The converse is immediate.
\end{proof}

\begin{remark}\label{rem:comparison}
Proposition~\ref{prop:bounded-radial} shows that radial attractivity with
arbitrary bounded boundary data is degenerate.  By contrast, bounded-data
Pringsheim attractivity and both $c_0$ notions admit nontrivial examples.
The word ``neutral'' must therefore always be interpreted relative to
both a boundary class and a convergence mode.
\end{remark}

\section{Exact word-sum criteria for \texorpdfstring{$c_0$}{c0} attractivity}\label{sec:words}
For $p,q\ge0$ let $W_{p,q}=W_{p,q}(A,B)$ denote the sum of all words
in $A$ and $B$ containing exactly $p$ copies of $A$ and $q$ copies of $B$;
set $W_{0,0}=I$.  We use the convention $W_{p,q}=0$ if either index is
negative.  No commutativity is assumed.

The noncommutative word expansion of the formal resolvent
\[
 (I-zA-wB)^{-1}=\sum_{p,q\ge0}W_{p,q}z^pw^q
\]
gives the following representation (compare \cite{BourgetMcMillenSIMAX}):
\begin{equation}\label{eq:representation}
 x_{i,j}
 =\sum_{q=0}^{j-1}W_{i-1,q}A\,x_{0,j-q}
  +\sum_{p=0}^{i-1}W_{p,j-1}B\,x_{i-p,0}.
\end{equation}
The formula follows either by induction or by comparing formal
coefficients in the resolvent identity.

\begin{theorem}[Exact $c_0$ attractivity criteria]\label{thm:words}
Let $A,B\in\B(X)$, and assume the FM system is Lyapunov stable.
Then the following equivalences hold.
\begin{enumerate}[label=\textup{(\roman*)},leftmargin=2.8em]
\item \label{item:word-P}
The system is Pringsheim attractive on $\Xb_0$ if and only if,
for every $v\in X$,
\begin{equation}\label{eq:word-P}
 \begin{aligned}
 W_{p,q}A\,v&\longrightarrow0,\\
 W_{p,q}B\,v&\longrightarrow0
 \end{aligned}
 \qquad\text{as }\min(p,q)\to\infty.
\end{equation}
\item \label{item:word-R}
The system is radially attractive on $\Xb_0$ if and only if,
for every $v\in X$,
\begin{equation}\label{eq:word-R}
 \begin{aligned}
 W_{p,q}A\,v&\longrightarrow0,\\
 W_{p,q}B\,v&\longrightarrow0
 \end{aligned}
 \qquad\text{as }p+q\to\infty.
\end{equation}
\end{enumerate}
\end{theorem}
\begin{proof}
Consider boundary data supported at $x_{0,1}=v$, with every other
boundary value zero.  By \eqref{eq:representation},
\begin{equation}\label{eq:impulse-A}
 x_{p+1,q+1}=W_{p,q}A\,v\qquad(p,q\ge0).
\end{equation}
Likewise, when the only nonzero boundary datum is $x_{1,0}=v$,
\begin{equation}\label{eq:impulse-B}
 x_{p+1,q+1}=W_{p,q}B\,v\qquad(p,q\ge0).
\end{equation}
These two tests prove necessity in both convergence modes.

For sufficiency, suppose first that the boundary data have finite support,
contained in positions $1,\ldots,N$ on each axis.  By
\eqref{eq:representation}, the solution is a sum of at most $2N$
terms of the form $W_{i-1,j-s}A\,x_{0,s}$ or
$W_{i-r,j-1}B\,x_{r,0}$, where $1\le s,r\le N$
and a term is omitted if an index is negative.
Under \eqref{eq:word-P}, every such term tends to zero as
$\min(i,j)\to\infty$; under \eqref{eq:word-R}, it tends to zero
as $i+j\to\infty$.  Thus finitely supported data produce the
specified convergence.

For general $\xi\in\Xb_0$, choose finitely supported
$\xi^{(N)}$ with $\norm{\xi-\xi^{(N)}}_\infty\to0$.
Lyapunov stability yields, uniformly in $i,j$,
\[
 \norm{x_{i,j}(\xi)-x_{i,j}(\xi^{(N)})}
 \le C\norm{\xi-\xi^{(N)}}_\infty.
\]
Approximation by the decaying solutions $x(\xi^{(N)})$ completes
both sufficiency arguments.
\end{proof}

\begin{corollary}[Finite-dimensional formulation]\label{cor:operator-norm}
If $X=\C^n$, then the conditions in
\eqref{eq:word-P} and \eqref{eq:word-R} may be replaced by
\begin{align*}
 \norm{W_{p,q}A}+\norm{W_{p,q}B}&\longrightarrow0
 &&\text{as }\min(p,q)\to\infty,\\
 \norm{W_{p,q}A}+\norm{W_{p,q}B}&\longrightarrow0
 &&\text{as }p+q\to\infty,
\end{align*}
respectively.
\end{corollary}
\begin{proof}
On a finite-dimensional space, strong operator convergence and
operator-norm convergence coincide for uniformly indexed families.
\end{proof}

\begin{lemma}[Decay on fixed strips]\label{lem:strips}
Suppose that $\rho(A)<1$, $\rho(B)<1$ and the boundary data belong
to $\Xb_0$.  Then, for each fixed $j\ge1$,
\[
 x_{i,j}\longrightarrow0\quad(i\to\infty),
\]
and, for each fixed $i\ge1$,
\[
 x_{i,j}\longrightarrow0\quad(j\to\infty).
\]
No Lyapunov-stability assumption is needed.
\end{lemma}
\begin{proof}
Since $\rho(A)<1$, there are $M\ge1$ and $0<r<1$ for which
$\norm{A^m}\le Mr^m$ for all $m\ge0$.  A sequence satisfying
$y_m=Ay_{m-1}+f_m$, with $f_m\to0$, also tends to zero:
iterate the recurrence and split the absolutely summable convolution
into a finite head and a small tail.
For $j=1$, view \eqref{eq:FM} as a recurrence in $i$, with input
$B x_{i,0}\to0$.  The preceding observation gives $x_{i,1}\to0$.
Induct on $j$, using $B x_{i,j-1}\to0$ as the forcing term.
The fixed-$i$ assertion follows symmetrically, using $\rho(B)<1$.
\end{proof}

\begin{theorem}[Pringsheim versus radial attractivity]\label{thm:radial-pringsheim}
Let $A,B\in\B(X)$ and suppose the FM system is Lyapunov stable.
\begin{enumerate}[label=\textup{(\alph*)},leftmargin=2.8em]
\item If the system is radially attractive on $\Xb_0$, then
$A^m v\to0$ and $B^m v\to0$ for every $v\in X$.
\item If $\rho(A)<1$ and $\rho(B)<1$, then Pringsheim and radial
attractivity on $\Xb_0$ are equivalent.
\item If $X=\C^n$, then
\begin{equation}\label{eq:finite-radial}
 \boxed{\begin{aligned}
 &c_0\text{-radial attractivity}\\
 &\quad\Longleftrightarrow
 c_0\text{-Pringsheim attractivity}
 \ \text{and}\ \rho(A)<1,\ \rho(B)<1.
 \end{aligned}}
\end{equation}
\end{enumerate}
\end{theorem}
\begin{proof}
For part (a), the impulse formulas \eqref{eq:impulse-A} and
\eqref{eq:impulse-B}, evaluated at $q=0$ and $p=0$, give
\[
 x_{m+1,1}=A^{m+1}v,
 \qquad x_{1,m+1}=B^{m+1}v,
\]
respectively.  Radial attractivity forces these powers to converge
strongly to zero.

Radial attractivity always implies Pringsheim attractivity.
Conversely, assume the strict axial spectral bounds and Pringsheim
attractivity.  Fix $\varepsilon>0$.  Pringsheim attractivity makes the
solution smaller than $\varepsilon$ whenever both indices exceed
some $N$.  Lemma~\ref{lem:strips} gives decay along each of the
finitely many rows $1,\ldots,N-1$ and columns $1,\ldots,N-1$.
Taking a common cutoff for these strips proves radial attractivity,
establishing (b).  In finite dimensions, strong convergence of $A^m$
and $B^m$ is equivalent to $\rho(A)<1$ and $\rho(B)<1$,
which gives (c).
\end{proof}

\begin{remark}\label{rem:strong-axes}
On a general Banach space, strong stability of the axial powers is
necessary for $c_0$-radial attractivity.  The proof of sufficiency above
uses the stronger hypotheses $\rho(A)<1$ and $\rho(B)<1$, which ensure
exponentially summable powers.  We make no assertion here that strong
axial stability alone is sufficient.
\end{remark}

\section{Transfer operators and a spectral characterization}
\label{sec:transfer}
Let $m$ denote normalized arc-length measure on $\T$.
Assume throughout this section that
\begin{equation}\label{eq:axial-strict}
 \rho(A)<1,\qquad\rho(B)<1.
\end{equation}
Define
\begin{equation}\label{eq:transfer}
 T(w)=(I-wB)^{-1}A,\qquad
 U(z)=(I-zA)^{-1}B.
\end{equation}
By \eqref{eq:axial-strict}, these operator-valued functions are
holomorphic on neighborhoods of the closed unit disk.
Their powers have the absolutely convergent expansions
\begin{equation}\label{eq:transfer-expansions}
 \begin{aligned}
 T(w)^r&=\sum_{q\ge0}W_{r-1,q}A\,w^q,\\
 U(z)^r&=\sum_{p\ge0}W_{p,r-1}B\,z^p,
 \end{aligned}
 \qquad r\ge1.
\end{equation}
These follow formally by factoring $I-zA-wB$ in the two orders
and then by analytic continuation.

\begin{lemma}[Power bounds from Lyapunov stability]\label{lem:transfer-power}
Suppose \eqref{eq:axial-strict} holds and the FM system is
Lyapunov stable, with constant $C$ in \eqref{eq:uniform-bound}.
Then
\begin{equation}\label{eq:power-bound}
 \sup_{r\ge1}\sup_{w\in\T}\norm{T(w)^r}\le C,
 \qquad
 \sup_{r\ge1}\sup_{z\in\T}\norm{U(z)^r}\le C.
\end{equation}
In particular, both transfer operators have spectral radius at most
one at every point of the unit circle.
\end{lemma}
\begin{proof}
Fix $r\ge1$, $w\in\T$, $v\in X$, and an integer $j\ge1$.
Set all boundary values on $j=0$ equal to zero, and prescribe
\[
 x_{0,j-q}=w^qv,\qquad 0\le q\le j-1,
\]
with the remaining boundary values zero.  These data have finite
support and supremum norm at most $\norm v$.  Formula
\eqref{eq:representation} gives
\[
 x_{r,j}=\sum_{q=0}^{j-1}W_{r-1,q}A\,w^qv,
\]
so Lyapunov stability bounds the displayed partial sum by
$C\norm v$.  Let $j\to\infty$, using absolute convergence of
\eqref{eq:transfer-expansions}.  We obtain
$\norm{T(w)^rv}\le C\norm v$.
The same construction with the coordinate directions interchanged
gives the estimate for $U$.
The spectral-radius conclusion follows from the spectral-radius formula.
\end{proof}

\begin{theorem}[Almost-everywhere strong-stability criterion]
\label{thm:strong-ae}
Let $A,B\in\B(X)$ satisfy \eqref{eq:axial-strict}, and suppose the
FM system is Lyapunov stable.  Assume that for almost every $w\in\T$,
\begin{equation}\label{eq:ae-T}
 T(w)^r v\longrightarrow0\qquad(r\to\infty)
 \quad\text{for every }v\in X,
\end{equation}
and that for almost every $z\in\T$,
\begin{equation}\label{eq:ae-U}
 U(z)^r v\longrightarrow0\qquad(r\to\infty)
 \quad\text{for every }v\in X.
\end{equation}
Then the FM system is radially attractive, and hence asymptotically
stable, on $\Xb_0$.
\end{theorem}
\begin{proof}
By Lemma~\ref{lem:transfer-power}, the norms of $T(w)^r$ are
bounded uniformly in $r,w$.  For any fixed $v\in X$, the map
$w\mapsto T(w)^rv$ is continuous on $\T$.  Dominated convergence,
together with \eqref{eq:ae-T}, gives
\begin{equation}\label{eq:strong-integral}
 \frac1{2\pi}\int_0^{2\pi}\norm{T(e^{it})^rv}\,dt\longrightarrow0.
\end{equation}
The Fourier coefficient formula and \eqref{eq:transfer-expansions}
imply, for every $q\ge0$,
\[
 W_{r-1,q}A\,v
 =\frac1{2\pi}\int_0^{2\pi}
 T(e^{it})^rv\,e^{-iqt}\,dt.
\]
It follows that
\begin{equation}\label{eq:coefficient-T-strong}
 \sup_{q\ge0}\norm{W_{r-1,q}A\,v}\longrightarrow0
 \qquad(r\to\infty).
\end{equation}
The analogous argument for $U$ gives
\begin{equation}\label{eq:coefficient-U-strong}
 \sup_{p\ge0}\norm{W_{p,r-1}B\,v}\longrightarrow0
 \qquad(r\to\infty).
\end{equation}
In particular, both word coefficients converge strongly to zero
as $\min(p,q)\to\infty$.  By Theorem~\ref{thm:words}(i), the
system is Pringsheim attractive on $\Xb_0$.  The strict axial
bounds and Theorem~\ref{thm:radial-pringsheim}(b) upgrade this
to radial attractivity.
\end{proof}

\begin{corollary}[Measure-zero critical sets]\label{cor:measure-zero}
Let $A,B\in\B(X)$ satisfy \eqref{eq:axial-strict}, and suppose the
FM system is Lyapunov stable.  Define
\begin{equation}\label{eq:critical-sets}
 \begin{aligned}
 E_T&=\{w\in\T:\rho(T(w))=1\},\\
 E_U&=\{z\in\T:\rho(U(z))=1\}.
 \end{aligned}
\end{equation}
If $E_T$ and $E_U$ both have Lebesgue measure zero, then the system
is asymptotically stable on $\Xb_0$ with respect to radial convergence
(and therefore also with respect to Pringsheim convergence).
\end{corollary}
\begin{proof}
Lemma~\ref{lem:transfer-power} gives $\rho(T(w))\le1$ and
$\rho(U(z))\le1$ on $\T$.  For $w\notin E_T$, the spectral-radius
formula implies $\norm{T(w)^r}\to0$.  Similarly,
$\norm{U(z)^r}\to0$ for $z\notin E_U$.  The hypotheses of
Theorem~\ref{thm:strong-ae} therefore hold.
\end{proof}

\begin{remark}[Norm-valued strengthening]\label{rem:norm-L1}
Under the hypotheses of Corollary~\ref{cor:measure-zero}, the same
argument gives convergence in the operator-norm integral:
\[
 \int_0^{2\pi}\norm{T(e^{it})^r}\,dt\to0,
 \qquad
 \int_0^{2\pi}\norm{U(e^{it})^r}\,dt\to0.
\]
Hence the suprema in \eqref{eq:coefficient-T-strong} and
\eqref{eq:coefficient-U-strong} tend to zero in operator norm,
not merely strongly.  The strong-operator formulation of
Theorem~\ref{thm:strong-ae} is useful precisely when critical sets
may have positive measure.
\end{remark}

\begin{proposition}[Rigidity of finite-matrix critical sets]
\label{prop:semialgebraic}
Suppose $X=\C^n$, \eqref{eq:axial-strict} holds, and the system is
Lyapunov stable.  Each of the sets $E_T$ and $E_U$ is a finite union
of points and arcs of $\T$.  Consequently,
\[
 m(E_T)=0\iff E_T\text{ is finite},\qquad
 m(E_U)=0\iff E_U\text{ is finite}.
\]
\end{proposition}
\begin{proof}
The entries of $T(w)$ are rational functions, with no poles on
$\T$.  Writing $w=x+iy$ and $\lambda=u+iv$, the condition that
$\lambda$ be a unimodular eigenvalue of $T(w)$ can be expressed by
real polynomial equalities and inequalities, including
\[
 x^2+y^2=1,\qquad u^2+v^2=1,
\]
after clearing the nonvanishing denominator.
By Lemma~\ref{lem:transfer-power}, $\rho(T(w))\le1$, so $E_T$
is precisely the projection onto $(x,y)$ of this real
semialgebraic set.  The Tarski--Seidenberg theorem implies that
$E_T$ is semialgebraic.  A semialgebraic subset of a circle is a
finite union of points and arcs (up to endpoints); see
\cite{BasuPollackRoy}.  Thus an infinite $E_T$ contains an arc and
has positive arc-length measure.  The proof for $E_U$ is identical.
\end{proof}

\subsection{Necessity and the finite-dimensional equivalence}
The preceding measure-zero result is sufficient for bounded
operators on Banach spaces.  For finite matrices, the converse
follows from the uniform coefficient bounds already implicit in
Lyapunov stability.

\begin{lemma}[Uniform coefficient bounds]\label{lem:uniform-wiener}
Let $A,B\in M_n(\C)$ and suppose the FM system is Lyapunov stable.
For every $r\ge1$ and matrix indices $j,k\in\{1,\ldots,n\}$,
\begin{equation}\label{eq:uniform-entry-l1}
 \sum_{q=0}^\infty |(W_{r-1,q}A)_{jk}|\le C,
 \qquad
 \sum_{p=0}^\infty |(W_{p,r-1}B)_{jk}|\le C,
\end{equation}
where $C$ is independent of $r,j,k$ and is the Lyapunov stability
constant for the Euclidean boundary norm.
\end{lemma}
\begin{proof}
Fix $r,j,k$ and $N\ge1$.  For $0\le q<N$, put
$K_{r,q}=W_{r-1,q}A$, and choose unimodular scalars $\alpha_q$
satisfying
$\alpha_q(K_{r,q})_{jk}=|(K_{r,q})_{jk}|$.
Prescribe the boundary data
\[
 x_{0,N-q}=\alpha_q e_k\quad(0\le q<N),\qquad
 x_{i,0}=0\quad(i\ge1),
\]
and set all other boundary values to zero.  For \emph{each finite}
$N$, these boundary sequences have finite support and therefore lie
in $c_0$, even though the nonzero coefficients have modulus one.
Their supremum norm is one.  The representation formula gives
\[
 (x_{r,N})_j=\sum_{q=0}^{N-1}|(K_{r,q})_{jk}|,
\]
and the Lyapunov estimate yields
\[
 \sum_{q=0}^{N-1}|(K_{r,q})_{jk}|\le C
 \qquad\text{for all }N.
\]
These partial sums are nondecreasing and bounded by the \emph{same}
constant $C$, independent of $N$, so their limit is bounded by $C$.
No limiting boundary sequence is required to belong to $c_0$.
The second estimate follows by interchanging the coordinate axes.
\end{proof}

\begin{lemma}[Decay of transfer powers in mean square]
\label{lem:transfer-L2}
Suppose $A,B\in M_n(\C)$, the FM system is Lyapunov stable,
$\rho(A),\rho(B)<1$, and the system is radially attractive for
$c_0$ boundary data.  Then
\begin{equation}\label{eq:transfer-L2}
 \int_{\T}\|T(w)^r\|_F^2\,dm(w)\longrightarrow0,
 \qquad
 \int_{\T}\|U(z)^r\|_F^2\,dm(z)\longrightarrow0,
\end{equation}
where $\|\cdot\|_F$ denotes the Frobenius norm.
\end{lemma}
\begin{proof}
By Theorem~\ref{thm:words} and finite-dimensionality, the quantity
\[
 \delta_r=\sup_{q\ge0}\|W_{r-1,q}A\|\longrightarrow0
 \qquad(r\to\infty).
\]
Using the analytic expansions \eqref{eq:transfer-expansions}
and scalar Parseval for each matrix entry,
\begin{align*}
 \int_{\T}\|T(w)^r\|_F^2\,dm(w)
  &=\sum_{j,k=1}^n\sum_{q=0}^\infty
      |(W_{r-1,q}A)_{jk}|^2\\
  &\le \sum_{j,k=1}^n
       \bigl(\sup_{q\ge0}|(W_{r-1,q}A)_{jk}|\bigr)
       \sum_{q=0}^\infty |(W_{r-1,q}A)_{jk}|\\
  &\le n^2 C\,\delta_r\longrightarrow0,
\end{align*}
by Lemma~\ref{lem:uniform-wiener}.  The proof for $U$ is symmetric.
\end{proof}

\Needspace{8\baselineskip}
\begin{theorem}[Finite-dimensional spectral characterization]
\label{thm:finite-characterization}
Let $A,B\in M_n(\C)$.  The following are equivalent:
\begin{enumerate}[label=\textup{(\roman*)},leftmargin=2.8em]
\item\label{item:finite-asymp}
The FM system is asymptotically stable for $c_0$ boundary data
with radial convergence.
\item\label{item:finite-zero}
The FM system is Lyapunov stable, $\rho(A)<1$, $\rho(B)<1$,
and $m(E_T)=m(E_U)=0$.
\item\label{item:finite-finite}
The FM system is Lyapunov stable, $\rho(A)<1$, $\rho(B)<1$,
and both $E_T$ and $E_U$ are finite.
\end{enumerate}
\end{theorem}
\begin{proof}
Assume \textup{(i)}.  By the single-impulse identities
\eqref{eq:impulse-A} and \eqref{eq:impulse-B} with one word index
zero, radial attractivity implies $A^rv\to0$ and $B^rv\to0$ for every
$v\in\C^n$.  Hence $\rho(A)<1$ and $\rho(B)<1$.  Lyapunov stability
is part of \textup{(i)} (and also follows from
Proposition~\ref{prop:radial-implies-lyap}).

We may therefore use the transfer matrices $T$ and $U$.
For every $w\in E_T$, the spectral-radius identity gives
\[
 1=\rho(T(w)^r)\le\|T(w)^r\|_F
 \qquad(r\ge1).
\]
Consequently, Lemma~\ref{lem:transfer-L2} yields
\[
 m(E_T)\le \int_{\T}\|T(w)^r\|_F^2\,dm(w)\longrightarrow0.
\]
Thus $m(E_T)=0$, and the same argument shows $m(E_U)=0$.
This proves \textup{(ii)}.

Proposition~\ref{prop:semialgebraic} proves that \textup{(ii)}
and \textup{(iii)} are equivalent for finite matrices.
Finally, \textup{(ii)} implies \textup{(i)} by
Corollary~\ref{cor:measure-zero}, which supplies radial
attractivity, together with the assumed Lyapunov stability.
\end{proof}

\begin{remark}[Equivalent formulation in terms of toral zeros]
\label{rem:toral-zeros}
Under the hypotheses of Lyapunov stability and
$\rho(A),\rho(B)<1$, define the toral zero set
\[
    Z(A,B)
    :=\{(z,w)\in\mathbb{T}^2:
    \det(I-zA-wB)=0\}.
\]
The factorizations
\[
    I-zA-wB=(I-wB)(I-zT(w))
\]
and
\[
    I-zA-wB=(I-zA)(I-wU(z)),
\]
together with Lemma~\ref{lem:transfer-power}, show that
$E_T$ and $E_U$ are precisely the projections of
$Z(A,B)$ onto the second and first coordinates,
respectively.

For each fixed $w\in\mathbb{T}$, the polynomial
\[
    z\longmapsto\det(I-zA-wB)
\]
has degree at most $n$ and is not identically zero,
since its constant term is $\det(I-wB)\neq0$.
Thus each fiber over $w$ contains at most $n$ points.
The analogous statement holds with $z$ fixed.
Consequently,
\[
    E_T\text{ is finite}
    \quad\Longleftrightarrow\quad
    E_U\text{ is finite}
    \quad\Longleftrightarrow\quad
    Z(A,B)\text{ is finite}.
\]
In particular, the finiteness condition in
Theorem~\ref{thm:finite-characterization} may equivalently
be replaced by finiteness of either critical set
alone, or by finiteness of the toral zero set.
\end{remark}

\begin{remark}[Why the Lyapunov hypothesis is indispensable]
\label{rem:lyap-essential}
The hypotheses $\rho(A),\rho(B)<1$ and finiteness of $E_T,E_U$
do not imply Lyapunov stability.  An explicit quartic-contact
counterexample is given in Example~\ref{ex:quartic-unstable}.
Thus Theorem~\ref{thm:finite-characterization} is a spectral
characterization \emph{within the Lyapunov-stable class}, not a
spectral substitute for Lyapunov stability.
\end{remark}

\section{Structural stability, neutral stability, and boundary conditions}
\label{sec:structural}
This section specializes to $X=\C^n$.  The term \emph{structural
stability} is used in its customary multidimensional spectral sense;
we do not mean robustness of an abstract dynamical system under
nonlinear perturbations.

\subsection{Structural versus asymptotic stability}
\begin{definition}[Structural stability]\label{def:structural}
The system $\Sc(A,B)$ is \emph{structurally stable} if
\begin{equation}\label{eq:structural}
 \det(I-zA-wB)\ne0
 \qquad ((z,w)\in\overline{\mathbb D}^{\,2}).
\end{equation}
Equivalently, the spectral pencil has strictly subunit toral radius,
\begin{equation}\label{eq:strict-torus}
 \rhoT(A,B):=\max_{|z|=|w|=1}\rho(zA+wB)<1.
\end{equation}
\end{definition}

\begin{lemma}\label{lem:struct-torus}
For finite matrices, conditions \eqref{eq:structural} and
\eqref{eq:strict-torus} are equivalent.
\end{lemma}
\begin{proof}
Suppose \eqref{eq:structural} holds but a toral pencil
$P=zA+wB$ has an eigenvalue $\lambda$ with $|\lambda|\ge1$.
Then
\[
 \det\!\left(I-\frac z\lambda A-\frac w\lambda B\right)=0,
\]
contrary to \eqref{eq:structural}.  Compactness of $\T^2$ gives
the uniform strict bound in \eqref{eq:strict-torus}.

Conversely, suppose that $r=\rhoT(A,B)<1$ and choose
$r<\sigma<1$.  The resolvent formula for matrix powers on the
circle $|\lambda|=\sigma$ gives
\[
 \sup_{(z,w)\in\T^2}\|(zA+wB)^k\|
 \le C\sigma^k\qquad(k\ge0),
\]
with a constant independent of the toral parameters.  For unit
vectors $v$ and unit dual vectors $f$, the function
$f((zA+wB)^kv)$ is holomorphic separately in $z,w$.
The maximum-modulus principle in each variable therefore extends
the same bound to the closed bidisk.  Thus
$\rho(zA+wB)\le\sigma<1$ throughout the closed bidisk,
which implies \eqref{eq:structural}.
\end{proof}

\begin{theorem}[Structural stability under bounded boundary data]
\label{thm:structural-bounded}
Let $A,B\in M_n(\C)$.  The following statements are equivalent:
\begin{enumerate}[label=\textup{(\roman*)},leftmargin=3em]
\item\label{item:struct} $\Sc(A,B)$ is structurally stable.
\item\label{item:torus} $\rhoT(A,B)<1$.
\item\label{item:linf-asymp} $\Sc(A,B)$ is asymptotically stable for
 $\Xb_\infty$ boundary data with Pringsheim convergence.
\item\label{item:linf-attract} $\Sc(A,B)$ is Pringsheim attractive for
 $\Xb_\infty$ boundary data.
\item\label{item:exp-interior} There are $C>0$ and $0<\theta<1$
 such that for all bounded boundary data $\xi$,
 \begin{equation}\label{eq:exp-interior}
 \|x_{i,j}(\xi)\|
 \le C(\theta^i+\theta^j)\|\xi\|_\infty,
 \qquad i,j\ge1.
 \end{equation}
\end{enumerate}
\end{theorem}
\begin{proof}
Lemma~\ref{lem:struct-torus} proves the equivalence of
\textup{(i)} and \textup{(ii)}.
Suppose \textup{(i)} holds.  Since the polynomial determinant
has no zeros on the closed bidisk, it has no zeros on a slightly
larger closed bidisk $|z|,|w|\le R$, for some $R>1$.
The matrix resolvent has the expansion
\[
 (I-zA-wB)^{-1}=\sum_{p,q\ge0}W_{p,q}z^pw^q,
\]
where $W_{p,q}$ are the word sums from
Section~\ref{sec:words}.  Cauchy's coefficient estimates on
$|z|=|w|=R$ give
\[
 \|W_{p,q}\|\le M R^{-p-q}\qquad(p,q\ge0).
\]
Inserting this estimate into \eqref{eq:representation}, and
summing the two geometric series, proves \eqref{eq:exp-interior}
with $\theta=R^{-1}$ and an adjusted constant $C$.
Thus \textup{(i)} implies \textup{(v)}.  Condition \textup{(v)}
implies Lyapunov stability and Pringsheim attractivity, hence
\textup{(iii)} and \textup{(iv)}.

For the remaining implication, Pringsheim attractivity for all
bounded data implies Lyapunov stability by
\cite{BourgetMcMillenAttractivity}.  The spectral characterization
of bounded-boundary/Pringsheim asymptotic stability in
\cite{BourgetMcMillenSIMAX,BourgetMcMillenMultidim}
then yields \textup{(ii)}.  This closes the chain of equivalences.
\end{proof}

\begin{remark}[Exponential versus asymptotic stability]\label{rem:exp-bachelier}
The exponential resolvent-coefficient estimate in the proof is also
the mechanism behind the equivalence between structural stability and
exponential stability in \cite{BachelierIJC,BachelierConnections}.
The distinction in those papers is that their \emph{asymptotic}
stability assumption, unlike their exponential criterion, tests
attractivity only on vanishing boundary data.  Equation
\eqref{eq:exp-interior} gives an exponential decay estimate in the
Pringsheim region; it does not assert radial decay under arbitrary
bounded boundary excitation.
\end{remark}

\subsection{Neutral systems and dispersive critical modes}
\begin{example}[The scalar critical system of Bachelier et al.]
\label{ex:scalar}
Take $X=\C$ and $A=a$, $B=b$, where $0<a,b<1$ and $a+b=1$;
the original counterexample in \cite{BachelierIJC} takes
$a=b=1/2$.  By convexity,
\[
 |x_{i,j}|\le a|x_{i-1,j}|+b|x_{i,j-1}|,
\]
so the system is Lyapunov stable.  But
\[
 \det(I-A-B)=1-a-b=0,
\]
and hence it is not structurally stable.  Indeed, bounded
boundary data $x_{0,j}=x_{i,0}=1$ generate the constant
interior solution $x_{i,j}=1$, so bounded-data Pringsheim
attractivity fails.

By contrast, the word sums are
\[
 W_{p,q}=\binom{p+q}{p}a^p b^q.
\]
The maximal term in the binomial distribution satisfies
\begin{equation}\label{eq:binomial-bound}
 \sup_{p+q=N}\binom{N}{p}a^pb^q
 =O\big((N+1)^{-1/2}\big).
\end{equation}
Thus $W_{p,q}A$ and $W_{p,q}B$ tend to zero uniformly
as $p+q\to\infty$.  By Theorem~\ref{thm:words}, the system is
radially attractive for every $c_0$ boundary datum; together
with Lyapunov stability, it is asymptotically stable under the
convention of \cite{BachelierIJC}.

The transfer functions provide a second interpretation:
\begin{equation}\label{eq:scalar-transfer}
 T(w)=\frac{a}{1-bw},\qquad U(z)=\frac{b}{1-az}.
\end{equation}
Their moduli are less than one except at $w=1$ and $z=1$,
respectively.  Hence $E_T=E_U=\{1\}$ in the notation of
Section~\ref{sec:transfer}.  This is the simplest instance of
our measure-zero critical-set mechanism: a critical spectral mode
prevents decay for suitably persistent bounded boundary data,
while localized or vanishing inputs disperse and decay radially.
\end{example}

\begin{proposition}[Comparison of the four conventions]
\label{prop:implication}
For finite-dimensional FM systems, the following implications hold:
\begin{equation}\label{eq:hierarchy}
 \boxed{\begin{gathered}
 \text{structural stability}
 \ \Longleftrightarrow\
 \ell^\infty\text{-Pringsheim asymptotic stability}\\
 \Downarrow\ \text{(strict)}\\
 c_0\text{-radial asymptotic stability}\\
 \Downarrow\ \text{(strict)}\\
 c_0\text{-Pringsheim asymptotic stability}.
 \end{gathered}}
\end{equation}
Moreover, $\ell^\infty$-radial attractivity holds only when
$A=B=0$.
\end{proposition}
\begin{proof}
The top equivalence is Theorem~\ref{thm:structural-bounded}.
Its exponential coefficient bounds, combined with the impulse
representation and $c_0$ approximation in the proof of
Theorem~\ref{thm:words}, imply $c_0$-radial attractivity; Lyapunov
stability is automatic.  Radial attractivity implies Pringsheim
attractivity.  The first implication is strict by
Example~\ref{ex:scalar}.  The second is strict by
Example~\ref{ex:axis} below, with $A=1$, $B=0$.
The final assertion is Proposition~\ref{prop:bounded-radial}.
\end{proof}

\begin{remark}[What changes, and what does not]\label{rem:two-changes}
In this comparison the boundary class and the convergence region
change together.  The two choices are logically distinct, so the
Bachelier counterexample should not be attributed solely to the
boundary condition or solely to the convergence topology.
The implication diagram happens to be ordered for the
finite-dimensional FM recurrence; that fact is a theorem rather than
an immediate consequence of set inclusion.
Also, the equivalence at the top is specific to the
bounded-boundary/Pringsheim convention and should not be described
as an equivalence for arbitrary definitions of asymptotic stability.
\end{remark}

\begin{corollary}[Which bounded-boundary neutral systems become attractive?]
\label{cor:neutral-classification}
Suppose $A,B\in M_n(\C)$, the FM system is Lyapunov stable, and
$\rho_{\T}(A,B)=1$.  Then it is neutrally stable for bounded boundary
data and Pringsheim convergence.  It is asymptotically stable for
$c_0$ boundary data and radial convergence if and only if
\begin{equation}\label{eq:neutral-condition}
 \rho(A)<1,\qquad\rho(B)<1,\qquad E_T,E_U\text{ are finite}.
\end{equation}
The critical sets in \eqref{eq:neutral-condition} are defined only
after the two strict axial bounds have been imposed.
If \eqref{eq:neutral-condition} fails, the system remains
Lyapunov stable but nonattractive under the $c_0$-radial convention.
\end{corollary}
\begin{proof}
The bounded/Pringsheim equivalence
(Theorem~\ref{thm:structural-bounded}) makes a Lyapunov-stable
system with $\rho_\T(A,B)=1$ neutral in that convention.
Theorem~\ref{thm:finite-characterization} gives the if-and-only-if
assertion.  Finally, the boundary-space independence of Lyapunov
stability is Proposition~\ref{prop:lyap-equivalence}.
\end{proof}

In particular, a critical toral spectral radius does not by itself
prevent decay for vanishing boundary inputs: what matters is whether
the critical response disperses or persists along an axis or an
interior diagonal.  The following two examples illustrate the latter
mechanisms.

\begin{example}[Pringsheim versus radial convergence]\label{ex:axis}
Let $X=\C$ and $A=1$, $B=0$.  The solution is
\[
 x_{i,j}=x_{0,j}\qquad(i,j\ge1).
\]
The system is Lyapunov stable, and every $c_0$ boundary datum gives
Pringsheim decay because $x_{0,j}\to0$.  It is not radially
attractive on $c_0$: take $x_{0,1}=1$ and all other boundary values
zero.  Then $x_{i,1}=1$ for all $i\ge1$.  With bounded nonvanishing
boundary data, Pringsheim attractivity also fails.
\end{example}

\begin{example}[Failure of $c_0$ attractivity despite Lyapunov stability]
\label{ex:nilpotent}
On $X=\C^2$, put
\[
 A=\begin{pmatrix}0&1\\0&0\end{pmatrix},\qquad
 B=\begin{pmatrix}0&0\\1&0\end{pmatrix}.
\]
The recurrence reads
\[
 x^{(1)}_{i,j}=x^{(2)}_{i-1,j},\qquad
 x^{(2)}_{i,j}=x^{(1)}_{i,j-1}.
\]
Every component is propagated from a boundary component without
amplification, so the system is Lyapunov stable.  Furthermore,
\[
 x_{i,j}=x_{i-1,j-1}\qquad(i,j\ge2).
\]
Choose boundary data supported only at $x_{0,1}=e_2$.  Then
$x_{1,1}=e_1$ and
\[
 x_{m,m}=e_1\qquad(m\ge1).
\]
These data are finitely supported, yet Pringsheim (and hence radial)
attractivity fails.  The transfer spectra are
$\sigma(T(w))=\{0,w\}$ and $\sigma(U(z))=\{0,z\}$, so
$E_T=E_U=\T$.  This is the exceptional nilpotent mechanism
appearing in the finite-dimensional classification
\cite{BourgetMcMillenTwoByTwo}.
\end{example}

\begin{example}[Finite critical sets do not imply Lyapunov stability]
\label{ex:quartic-unstable}
Consider the $2\times2$ matrices
\[
 A=\begin{pmatrix}\frac47&0\\[2pt]\frac12&0\end{pmatrix},
 \qquad
 B=\begin{pmatrix}0&1\\[2pt]-\frac1{14}&0\end{pmatrix}.
\]
Here $\rho(A)=4/7<1$ and $\rho(B)=1/\sqrt{14}<1$.
The characteristic polynomial and the nonzero transfer eigenvalue are
\[
 F(z,w)=1+\frac{w^2}{14}-z\left(\frac47+\frac w2\right),
 \qquad \lambda(w)=\frac{8+7w}{14+w^2}.
\]
A direct calculation gives
\[
 |14+w^2|^2-|8+7w|^2=14|1-w|^4
 \qquad(|w|=1).
\]
By the maximum modulus principle, $|\lambda(w)|\leq 1$
throughout the closed unit disk. Hence $F$ has no zeros
in the open bidisk, and its unique toral zero is
$(z,w)=(1,1)$. Consequently,
$\rho_{\T}(A,B)=1$ and $E_T=E_U=\{1\}$.
Nevertheless, this system is Lyapunov unstable, as shown in
\cite{BourgetMcMillenTwoByTwo}.  Its critical eigenvalue has
quartic modulus contact but a nonzero cubic phase term:
\[
 -\log|\lambda(e^{it})|=\frac7{225}t^4+O(t^6),
 \qquad
 \arg\lambda(e^{it})=\frac13t+\frac{28}{405}t^3+O(t^5).
\]
The associated Wiener norms of transfer powers are unbounded.
Since Lyapunov stability is unchanged on passing from
$\ell^\infty$ to $c_0$ boundary sequences, the system remains
unstable under the $c_0$-radial convention.
\end{example}

\begin{table}[htbp]
\centering
\caption{Finite-dimensional critical systems with $\rho_{\T}(A,B)=1$.
Finiteness of transfer critical sets is used only when the axial
spectral radii are strictly less than one.}
\label{tab:neutral-types}
\small
\renewcommand{\arraystretch}{1.35}
\begin{tabular}{@{}>{\raggedright\arraybackslash}p{3.4in}>{\raggedright\arraybackslash}p{1.1in}>{\raggedright\arraybackslash}p{1.2in}@{}}
\toprule
Conditions & \shortstack[l]{Bounded/\\Pringsheim} & $c_0$/radial \\
\midrule
Lyapunov stable; strict axial radii; finite $E_T,E_U$ & Neutral & Asymptotic \\
Lyapunov stable; axial or critical-set condition fails & Neutral & Neutral \\
Lyapunov unstable (even with finite critical sets) & Unstable & Unstable \\
\bottomrule
\end{tabular}
\end{table}

\begin{remark}[Connection with the $2\times2$ classification]
\label{rem:2x2}
The Lyapunov-stable nonexceptional isolated-contact cases of
\cite{BourgetMcMillenTwoByTwo} have strict axial spectral radii
and finite transfer critical sets; hence they are $c_0$-radially
asymptotically stable by Corollary~\ref{cor:neutral-classification}.
By contrast, the exceptional nilpotent system remains neutral,
and the quartic-contact example above remains unstable, under
both boundary-data conventions.  The distinction concerns
attractivity, not Lyapunov stability.
\end{remark}

\section{Infinite-dimensional phenomena}\label{sec:examples}
The finite-dimensional condition in Theorem~\ref{thm:finite-characterization}
relies on semialgebraic rigidity of the critical sets and is not
necessary for general bounded operators on Banach spaces.
The following examples retain strict axial spectral radii and
Lyapunov stability but demonstrate two distinct obstructions to a
finite-critical-set formulation.

\begin{example}[An infinite null critical set]\label{ex:cantor}
Let $K\subset\T$ be a closed infinite set of arc-length measure
zero, such as the image of the middle-thirds Cantor set under
$t\mapsto e^{2\pi it}$.  Choose a sequence $(\zeta_k)$ dense in $K$
and let $X=\ell^2(\N)$.  Define a diagonal unitary operator by
\[
 D e_k=\overline{\zeta_k}\,e_k.
\]
Fix $a,b\in(0,1)$ with $a+b=1$, and set
\begin{equation}\label{eq:cantor-pair}
 A=aI,\qquad B=bD.
\end{equation}
Since $\norm A+\norm B=1$, the system is Lyapunov stable by
induction.  Both axial spectral radii are strictly less than one.
The transfer operators are
\[
 T(w)=a(I-bwD)^{-1},\qquad
 U(z)=\frac{b}{1-az}D.
\]
As $\sigma(D)=\{\overline\zeta:\zeta\in K\}$,
\[
 \rho(T(w))=\max_{\zeta\in K}
 \frac{a}{|1-bw\overline\zeta|},
 \qquad
 \rho(U(z))=\frac{b}{|1-az|}\quad (w,z\in\T).
\]
The first expression equals one precisely when $w\in K$,
while the second equals one precisely when $z=1$.
Consequently,
\begin{equation}\label{eq:cantor-critical}
 \boxed{E_T=K,\qquad E_U=\{1\}.}
\end{equation}
Corollary~\ref{cor:measure-zero} implies radial attractivity for
all $c_0(X)$ boundary data.  Nevertheless, bounded-data Pringsheim
attractivity fails: choosing any eigenvector $e_k$ and boundary
values matching the exact solution
\[
 x_{i,j}=\overline{\zeta_k}^{\,j}e_k
\]
produces a bounded nondecaying interior state.
Thus the system is neutral for bounded data but asymptotically
stable for $c_0$ data, with an infinite measure-zero critical set.
\end{example}

\begin{example}[Full critical spectrum, yet $c_0$-radial attractivity]
\label{ex:full-circle}
Let $X=L^2(\T)$ with normalized arc-length measure, and let
$D$ be the unitary multiplication operator
\[
 (Df)(\zeta)=\overline\zeta\,f(\zeta).
\]
Again take $A=aI$ and $B=bD$, where $0<a,b<1$ and $a+b=1$.
The system is Lyapunov stable and has the same strict axial
spectral bounds as in Example~\ref{ex:cantor}.
Since $\sigma(D)=\T$,
\[
 E_T=\T,\qquad E_U=\{1\}.
\]
Thus the measure-zero hypothesis fails as strongly as possible.
Nevertheless, for each fixed $w\in\T$, the operator $T(w)$
acts by multiplication by
\[
 \zeta\longmapsto\frac{a}{1-bw\overline\zeta}.
\]
Its modulus is strictly less than one except at the single point
$\zeta=w$.  The dominated convergence theorem on $L^2(\T)$
shows that $T(w)^r f\to0$ for every $f\in L^2(\T)$ and every
$w\in\T$.  Also, $\norm{U(z)}<1$ for $z\ne1$.
Therefore Theorem~\ref{thm:strong-ae} applies, and the system
is radially attractive for every $c_0(X)$ boundary input.

Alternatively, because $A$ and $B$ commute,
\[
 W_{p,q}=\binom{p+q}{p}a^pb^qD^q.
\]
The binomial estimate \eqref{eq:binomial-bound} gives
\[
 \norm{W_{p,q}A}+\norm{W_{p,q}B}
 \le\frac{C}{\sqrt{p+q+1}},
\]
which proves radial attractivity directly by
Theorem~\ref{thm:words}(ii).
This example shows that smallness of $E_T$ is sufficient but
\emph{not necessary}; in infinite dimensions, strong stability
and spectral radius less than one are genuinely different.
\end{example}

\section{Discussion and further questions}\label{sec:discussion}
The principal distinction in the paper is between stability of the
boundary-to-state operators and decay of their responses.  Lyapunov
stability is the same for $c_0$ and $\ell^\infty$ boundary spaces,
because finite-support boundary data test each finite interior state.
But asymptotic stability depends on both the boundary-data class and
the mode of convergence.  The Bachelier example $A=B=1/2$ is
Lyapunov stable and critical; it is neutral for bounded data with
Pringsheim convergence and asymptotically stable for $c_0$ data with
radial convergence.

Theorem~\ref{thm:finite-characterization} provides a spectral
criterion for this latter stability notion for arbitrary finite
matrices, without commutativity.  In the Lyapunov-stable class, radial
attractivity for $c_0$ inputs is equivalent to strict axial spectral
radii and finite transfer critical sets.  The main novelty in the
necessity argument is that Lyapunov stability supplies a uniform
absolute summability bound on scalar transfer coefficients even when
the test boundary sequences have support increasing with the
observation point.  Together with decay of each word coefficient,
this forces transfer-power decay in $L^2(\T)$ by Parseval and excludes
positive-measure critical sets.  The semialgebraic nature of
finite-dimensional critical sets then makes them finite.

This theorem complements rather than replaces a Lyapunov-stability
classification.  Even a single isolated toral contact may be
unstable: higher-order phase variation can force the transfer Wiener
norms to grow, as in Example~\ref{ex:quartic-unstable}.  It is
therefore essential to retain the Lyapunov hypothesis in the spectral
characterization.  Our results also complement work on asymptotic
stability for special FM matrix classes
\cite{BachelierLAA,BachelierConnections}, while making the
noncommutative word-sum and transfer-operator aspects explicit.

In Banach spaces, strong convergence is subtler than spectral-radius
strictness.  Theorem~\ref{thm:strong-ae} assumes almost-everywhere
strong stability of transfer powers, while
Corollary~\ref{cor:measure-zero} gives the useful sufficient condition
of measure-zero critical sets.  The $L^2(\T)$ multiplication example
shows that even a full-circle critical set can coexist with
$c_0$-radial attractivity.  Possible extensions include weakening
strict axial spectral bounds to suitable strong-stability and
summability hypotheses, developing checkable operator-valued
Wiener estimates, and extending the boundary-space/convergence
comparison to higher-dimensional recurrences.

\end{document}